\documentclass[11pt]{article}
\usepackage[margin=1in]{geometry}
\usepackage{amsmath,amssymb,amsthm,booktabs}
\usepackage[colorlinks=true,urlcolor=blue,linkcolor=blue,citecolor=blue]{hyperref}
\newtheorem{thm}{Theorem}
\newtheorem{lem}[thm]{Lemma}
\newtheorem{prop}[thm]{Proposition}
\newcommand{\C}{\mathcal C}
\newcommand{\Z}{\mathcal Z}
\newcommand{\F}{\mathcal F}
\newcommand{\code}[1]{\texttt{#1}}
\title{\vspace{-1.7em}Zero-forcing polynomials of complements of subcubic graphs and of graphs built by unions and joins}
\author{Anirudh Kishore}
\date{13 December 2026}
\begin{document}
\maketitle
\begin{abstract}
We prove that the zero-forcing polynomial of the complement of every
subcubic graph is unimodal. The proof compares triples and quadruples
of initially white vertices by counting incidences with pairs in a
family of neighborhoods. Log-concavity can fail in this class at every
order from 36 onward. Separately, an exact computation shows that 17
is the smallest order of a non-unimodal example obtainable by disjoint
union and complete join from graphs on at most ten vertices. The
minimum for unrestricted graphs remains open.
\end{abstract}

\section{Two restrictions on a counterexample}
All graphs are finite, simple and undirected. Given blue and white
vertices, a blue vertex with exactly one white neighbor may color it
blue. The initial blue set is \emph{zero forcing} if all vertices can
become blue. Following Boyer et al.~\cite{boyer}, write
\[
 \Z(G;x)=\sum_{j=0}^n c_j x^{n-j},\qquad
 c_j=\#\{W\subseteq V(G): |W|=j,\ V(G)\setminus W
                      \text{ is zero forcing}\}.
\]
We call such a white set $W$ successful. Reversing the coefficient
sequence preserves unimodality. We allow equal adjacent entries, so
failure means a strict decrease followed by some later strict increase.

Newton and Brimkov~\cite{nb} disproved general unimodality and asked
for the least possible order of a counterexample. We give two restrictions.
The first holds without an order bound. The second uses an exact
enumeration up to order 16.

\begin{thm}\label{main}
If $F=\overline G$ has maximum degree at most three, then $c_4\le c_3$
and $\Z(G;x)$ is unimodal. Here and below coefficients beyond the order
are zero.
\end{thm}

Let $\C_r$ be the closure of all nonempty graphs of order at most $r$
under disjoint union $\sqcup$ and complete join $\vee$. The join adds
all possible edges between the two factors.
\begin{thm}[Computer-assisted]\label{finite}
The least order of a graph in $\C_{10}$ whose zero-forcing polynomial
is not unimodal is 17.
\end{thm}
Thus any counterexample at orders 13--16 has a vertex missing at least
four other vertices and a terminal piece of order at least eleven under
the recursive decomposition in Section~\ref{census}. These conclusions
concern different aspects of the graph.

\newpage
\section{The subcubic complement theorem}
Successful sets form a down-set. Indeed, starting with extra blue
vertices preserves each legal force until its target has already turned
blue. The same argument shows that every maximal sequence of legal
forces leaves the same residual white set. To see this, compare any
sequence with a terminal coloring. Inductively, if a force in the
sequence has a target still white in that coloring, the source could
still force it there.

Suppose $\Delta(F)\le3$. At a first force, all but one white vertex
are neighbors of the forcer in $F$. Thus $c_j=0$ for $j\ge5$.
Let $\F$ be the family of successful triples $T$ which equal $N_F(u)$
for some vertex $u$, called a center of $T$. Write $t=|\F|$. Let $P$
be the graph on $V(G)$ whose edges are all pairs contained in members
of $\F$, and put $s=|E(P)|$.

\begin{lem}\label{centers}
Each $T\in\F$ has a unique center. Each edge of $P$ lies in at most
two members of $\F$, and $c_4\le(n-4)t$ for $n\ge4$.
\end{lem}
\begin{proof}
A successful pair cannot have three common neighbors in $F$. Both
vertices would have exactly the same three neighbors in $F$, so no
outside vertex in $G$ could distinguish the pair and begin forcing.
Every pair in $P$ is successful by downward closure.

A first force on $T$ requires a vertex adjacent in $F$ to exactly two
members of $T$. This vertex differs from every center. Two centers
would therefore give that pair three common neighbors in $F$.
Distinct triples sharing a pair have distinct centers, so the pair
lies in at most two triples. Finally, a first force on a successful
four-set leaves a triple $T$ which exhausts the forcer's neighborhood
in $F$. The fourth vertex is outside $T$ and its unique center,
leaving at most $n-4$ choices.
\end{proof}

\begin{lem}\label{ineq}
We have the following two bounds.
\begin{align}
 3c_3 &\ge (n-4)s+3t, \label{loose}\\
 c_3 &\ge (n-12)s+13t. \label{strong}
\end{align}
\end{lem}
\begin{proof}
Let $I$ count incidences of successful triples with edges of $P$.
Fix an edge $e\subset T=N_F(u)$ with $T\in\F$. For every
$x\notin T\cup\{u\}$, the triple $e\cup\{x\}$ succeeds because
$u$ forces $x$ first, leaving $e$. The triple $T$ itself succeeds.
Thus among the $n-2$ possible extensions only $x=u$ might fail.
If $e$ occurs twice, the two possible exceptions are distinct,
so no extension fails. Writing $m_e$ for this multiplicity gives
\[
 3c_3\ge I\ge\sum_{e\in E(P)}(n-4+m_e)=(n-4)s+3t .
\]
\newpage
For a vertex $v$ let $r_v$ count its triples in $\F$ and let $d_v$
be its degree in $P$. Distinct centers are neighbors of $v$ in $F$.
Each triple contributes two incidences at $v$ and each incident edge
is counted at most twice. Hence
\[
 0\le r_v\le3,\qquad r_v\le d_v\le2r_v,\qquad
 \binom{d_v}{2}\le 4d_v-3r_v .
\]
For the last inequality the difference is concave in $d_v$ and is
nonnegative at $r_v$ and $2r_v$ for $0\le r_v\le3$.

A triple containing $k$ edges of $P$ contributes
$k-\binom{k}{2}+\binom{k}{3}$ to the number of triples meeting at
least one edge. Apply this identity to successful triples. Pairs of
incident edges lie in unique triples, and all $t$ members of $\F$
are successful triangles of $P$. Consequently
\[
 c_3\ge I-\sum_v\binom{d_v}{2}+t
     \ge I-8s+10t\ge (n-12)s+13t .
\]
\end{proof}

\begin{proof}[Proof of Theorem~\ref{main}]
For $n\le7$ count incidences between successful four-sets and their
triples to obtain $4c_4\le(n-3)c_3$ when $n\ge4$. For $n<4$ the
conclusion is immediate. For $n\ge12$, $2s\ge3t$ by
Lemma~\ref{centers}, so \eqref{strong} gives $c_3\ge(n+1)t$.

For $8\le n\le11$, add $12-n$ times \eqref{loose} and $n-4$ times
\eqref{strong}. The terms in $s$ cancel, giving
\[
 (32-2n)c_3\ge(10n-16)t
 =\big[(32-2n)(n-4)+2(n-7)(n-8)\big]t .
\]
In all cases $c_3\ge c_4$ by the four-set bound.

It remains to rule out an earlier valley. Isolated vertices must start
blue, so remove them without changing the white counts. If $m$ vertices
remain, $c_1=m$. A pair succeeds precisely when some outside vertex
distinguishes its members. It can then force the first, and the
remaining singleton is nonisolated. Indistinguishable pairs are twins.
Twin classes are equivalence classes because their transpositions
are automorphisms, and transpositions $(ab),(bc)$ generate $(ac)$.
If $c_3>0$ there are at least three classes. The number of cross-class
pairs is at least $2m-3\ge m$, minimized by merging to three classes
and taking sizes $m-2,1,1$. Hence $c_2\ge c_1$ whenever a later
rise could matter. Together with $c_0=1$ and the trivial case $m=0$,
this proves unimodality.
\end{proof}

\newpage
\section{Log-concavity can fail in the same class}
Theorem~\ref{main} does not extend to log-concavity. The following
construction separates the two properties while keeping the complement
sparse. Log-concavity requires $c_j^2\ge c_{j-1}c_{j+1}$ at each
interior index.
\begin{prop}\label{sep}
For every $n\ge36$ there is a graph on $n$ vertices with subcubic
complement and $c_3^2<c_2 c_4$.
\end{prop}
\begin{proof}
For $n\ge6$ form $F_n$ from a four-cycle $01230$ by adding pendant
edges $04,15$ and a disjoint matching of size $\lfloor(n-6)/2\rfloor$.
Include one isolated vertex if needed. Set $G_n=\overline{F_n}$.

\begin{center}
\setlength{\unitlength}{1pt}
\begin{picture}(302,60)
\thinlines
\put(12,42){\line(1,0){126}}
\put(54,42){\line(0,-1){30}}
\put(96,42){\line(0,-1){30}}
\put(54,12){\line(1,0){42}}
\multiput(12,42)(42,0){4}{\circle*{4}}
\multiput(54,12)(42,0){2}{\circle*{4}}
\put(9,48){\small $4$}\put(51,48){\small $0$}
\put(93,48){\small $1$}\put(135,48){\small $5$}
\put(42,9){\small $3$}\put(103,9){\small $2$}
\put(165,27){\circle*{4}}\put(165,27){\line(1,0){22}}
\put(187,27){\circle*{4}}\put(198,24){$\cdots$}
\put(223,27){\circle*{4}}\put(223,27){\line(1,0){22}}
\put(245,27){\circle*{4}}\put(184,8){\small matching}
\put(280,27){\circle*{4}}\put(263,8){\small if odd}
\end{picture}

{\small The complement $F_n$. Only the two vertices labelled 0 and 1 have degree three.}
\end{center}
We claim that the white counts of $G_n$, starting at rank zero, are
\[
 1,\quad n,\quad \binom n2-\left\lfloor\frac{n-6}{2}\right\rfloor,
 \quad 6n-20,\quad 2n-8
\]
followed by zeros. Only endpoints of a matching edge are twins.
The two degree-three neighborhoods are $134$ and $025$, where
digits denote vertices. Both are successful. On $134$, vertex $2$
forces $4$ in $G_n$, leaving a successful pair. Symmetrically on
$025$, vertex $3$ forces $5$. Every extension of either triple by
a vertex outside the triple and its center succeeds. The triples are
disjoint, so no four-set is counted twice. This proves the formula
for $c_4$.

For $c_3$, a first move requires a pair with a common neighbor in
$F_n$. The possible pairs are $13,14,34,02,05,25$. For a triple
using an external vertex, the remaining two vertices must be one
of these pairs and the condition suffices by forcing the outsider.
This contributes $6(n-6)$. Within the six-vertex component a triple
succeeds exactly when some outside vertex has two neighbors in it
in $F_n$, since all residual pairs there succeed. Testing against
the neighborhoods $134,025,13,02$ leaves only $014,015,034,125$
unsuccessful. This adds sixteen triples.

Put $h=n-36$. The claimed difference satisfies
\[
 c_2c_4-c_3^2\ \ge\
 (n^2-2n+6)(n-4)-(6n-20)^2
 =h^3+66h^2+1118h+944>0
\]
for $h\ge0$. At $n=36$ the counts are $1,36,615,196,64$.
\end{proof}

The order 36 is sufficient for this construction. We do not know
the first order of such a failure among all subcubic complements.
As a check on the hand proof, the companion verifier evaluates the
incidence inequalities directly on the complements of all 5,389
unlabeled subcubic graphs of orders one through ten, and checks the
displayed family at orders 6--17 and 35--37.

\newpage
\section{Four polynomials for unions and joins}\label{census}
We recall the composition rule of~\cite{prior}. Put $O(t)=\sum c_jt^j$
and count three further classes by white-set size. Let $S$ count sets leaving at most one residual white vertex.
Call an initially blue vertex with no white neighbor a \emph{helper}.
Let $H,T$ count the sets in $O,S$, respectively, with an initial
helper. Every row has constant term one on a nonempty graph.

\begin{lem}\label{composition}
The order and the four polynomials $(O,S,H,T)$ determine the same
data after either disjoint union or complete join with another graph
of known data.
\end{lem}
\begin{proof}
In a disjoint union of $A$ and $B$ the residual white sets are
independent. Hence
\[
 O=O_AO_B,\qquad S=S_AO_B+O_AS_B-O_AO_B .
\]
The same two formulas on $(O_A-H_A,S_A-T_A)$ and
$(O_B-H_B,S_B-T_B)$ give $O-H,S-T$. Indeed a helper is absent
if and only if it is absent on both sides.

Write $a=|A|$, $b=|B|$, $u_A=a-[t]T_A$ and $u_B=b-[t]T_B$.
Each singleton leaves at most one white vertex. It lacks a helper
precisely when it is universal, so the $u$'s count universal vertices.
For complete join, writing $T_{\ge2}$ for the terms of degree at
least two, we obtain
\begin{align*}
 O=S &= S_A+S_B-1+(ab-u_Au_B)t^2
     +t\big(b T_{A,\ge2}+a T_{B,\ge2}\big),\\
 H=T &= T_A+T_B-1 .
\end{align*}
A join has no isolated vertices. If all whites lie on one side,
the opposite side can finish exactly when at most one white remains.
Two or more on both sides block every first move. A single white on
each side fails exactly when both are universal within their parts.
With at least two whites on one side and one outsider, the first move
must use a helper in the majority part to force the outsider. No mixed
white set has a helper in the join. These cases give the identities.
\end{proof}

To split a graph, take its connected components if it is disconnected.
Otherwise, if its complement is disconnected, take the induced graphs
on the components of the complement. Continue recursively until
neither operation applies. The decomposition is unique up to the
order of siblings, since a disconnected graph with at least two
vertices has connected complement. The operations alternate.
Flattening consecutive identical operations shows that $\C_r$ consists
exactly of graphs whose terminal pieces have at most $r$ vertices.

\newpage
\section{The finite computation}
\begin{proof}[Proof of Theorem~\ref{finite}]
We separate the calculation through order 16 into two parts.

\textit{Pieces of order at most nine.}
The earlier calculation~\cite{prior} generated all unlabeled graphs
through order nine using \code{geng}~\cite{nauty}. Merging identical four-row profiles left, by order,
\[
 1,\ 2,\ 4,\ 10,\ 31,\ 133,\ 874,\ 10{,}216,\ 224{,}044
\]
distinct profiles.
For larger orders, combine every pair of profiles whose orders add
to the desired order, using both operations. Equal-order pairs can
be unordered. Induction using Lemma~\ref{composition} proves coverage.
In a binary expression of order at most 16 at most one child can
exceed nine. Thus the implementation can stream upward from two
small inputs and append one small input per step. It tests every
decrease for a later rise. At order 16 the 3,018,093,756 root
expressions gave no failure. These expressions can repeat graph types.

\textit{A terminal piece of order ten.}
There can be only one such piece. It is connected with connected
complement. From all 11,716,571 connected graphs of order ten,
retain the 11,427,974 with connected complement. For each, combine
all siblings at its parent into one graph, then do the same at each
subsequent ancestor. Each sibling graph is arbitrary on at most six
vertices. Enumerate every ordered list of such graphs of total
order at most six, starting with either operation and alternating
thereafter. Test every prefix.

This representation is unique. In a union the distinguished child
is connected and is the only component of size at least ten.
The remaining components give exactly the appended graph.
In a join the same reasoning applies to complements. This also
proves that each listed construction has the intended terminal piece.
All coefficients are computed in integer arithmetic. No decrease
followed by a rise occurred in either calculation.

For sharpness, take
$G=(P_7\sqcup K_1)\vee(K_1\sqcup K_{2,2,2,2})$.
The multipartite graph is a join of four independent pairs, hence
$G\in\C_7$. The white counts are
\[
 1,\ 17,\ 132,\ 588,\ 573,\ 598,\ 269,\ 38
\]
followed by zeros. These follow from the recurrence or by literal
propagation on all $2^{17}$ subsets. In particular $588>573<598$.
\end{proof}

\begin{center}
\begin{tabular}{rrrr}
\toprule
Order & $\C_9$ & $\C_{10}\setminus\C_9$ & $\C_{10}$\\
\midrule
13 & 17,897,618 & 205,703,532 & 223,601,150\\
14 & 64,166,494 & 685,678,440 & 749,844,934\\
15 & 266,128,452 & 2,399,874,540 & 2,666,002,992\\
16 & 1,372,745,034 & 9,690,921,952 & 11,063,666,986\\
\bottomrule
\end{tabular}
\end{center}
\centerline{\small Graphs up to isomorphism. No unimodality failure occurs in the table.}

\newpage
\section{Checks, implementation and scope}
Let $g_j$ be the number of unlabeled graphs of order $j$.
For a fixed first operation and fixed ten-vertex piece the number of
lists adding $i$ vertices is $a_0=1$ and
$a_i=\sum_{j=1}^i g_j a_{i-j}$. For $i=1,\ldots,6$ the values
are $1,3,9,30,105,424$. Thus the new column is
$2\cdot11{,}427{,}974\,a_i$ for $i>0$.
An independent count uses $p_j$ terminal types, $d_j$ disconnected
types and $b_j$ connected types in $\C_r$. Complementation and
unique component multisets give
\[
 d_j=[t^j]\prod_{k<j}(1-t^k)^{-b_k},\qquad
 b_j=d_j+p_j,\qquad |\C_r(j)|=2d_j+p_j .
\]
Use $p_j=g_j-2d_j$ through $r$ and zero thereafter.
Both counts agree. In the added column even log-concavity held.
In the earlier column log-concavity fails at orders 15 and 16.

\paragraph{Independent checks.}
The Rust enumeration grows successful sets in reverse. Starting
at the empty set, add a neighbor of a helper. The enlarged set
succeeds by undoing the addition as the first force, and every
successful set arises this way by reversing a forcing sequence.
The separate \code{zfbit} CPU implementation packs the subset
frontier into machine words and initializes singleton and pair
ranks directly. It agreed coefficient by coefficient on all
11,427,974 ten-vertex inputs. Literal forward propagation also
checked both the ordinary and helper rows on 1,143 of those inputs
and the ordinary row of 16 composites at each of orders 13 and 16.

We also checked the aggregate output of every list. Append a constant
one to the twenty input counts for $O,H$ at ranks zero through nine,
giving a column $z$. Since the core is connected, $S=O$ and $T=H$.
For fixed siblings each output coefficient is linear in $z$ by
Lemma~\ref{composition}. A second program formed $M=\sum_z zz^\top$
over the core records. For each coefficient $v^\top z$ it recovered
the sum of squares as $v^\top Mv$ and the sum from the last column of
$M$. Both totals, summed over ranks and lists, matched the exhaustive
scan at every order. This check uses the same core records.

\paragraph{Performance.}
On an Intel Core i5-13500, the single-threaded bit-parallel
implementation took median times of 6.97 and 55.86 ms per 256 graphs
at orders 13 and 16. Forward simulation on the same graphs took
102 and 969 ms, respectively. These are five-pass medians for a
fixed synthetic corpus, with 64 repetitions per bit-parallel timing.
These timings cover only the CPU evaluators.
The CUDA backend was not used in this comparison.

\paragraph{Scope and disclosure.}
The unrestricted minimum remains open. The archived order-12 aggregate and the
witness give $[13,17]$ on the recorded evidence~\cite{prior}.
The original shard logs were unavailable for reaggregation. Neither theorem uses the order-12 census.
The proof for subcubic complements needs no enumeration.
AI tools assisted with the proofs, computations, tests and drafting.
This is a working preprint. \href{https://github.com/Invictine/zero-forcing-g25/tree/main/structural-bounds}{Code, verification outputs and sources} are available.


\begingroup\footnotesize
\begin{thebibliography}{9}
\setlength{\itemsep}{1pt}
\bibitem{boyer} K. Boyer et al. \href{https://doi.org/10.1016/j.dam.2018.11.033}{The zero forcing polynomial of a graph}. Discrete Appl. Math. 258 (2019), 35--48.
\bibitem{nb} T. Newton and B. Brimkov. \href{https://arxiv.org/abs/2611.11352}{Zero forcing is not unimodal}. arXiv:2611.11352 (2026).
\bibitem{prior} A. Kishore. \href{https://github.com/Invictine/zero-forcing-g25/tree/48b71f3d47ea60503b4b26981081990312574374/orders-13-16}{Structural restrictions on small graphs with non-unimodal zero-forcing polynomials}. Computational note, 12 December 2026.
\bibitem{nauty} B. D. McKay and A. Piperno. \href{https://pallini.di.uniroma1.it/}{Practical graph isomorphism, II}. J. Symbolic Comput. 60 (2014), 94--112.
\end{thebibliography}
\endgroup
\end{document}